\documentclass[11pt,a4paper,reqno]{amsart}
\usepackage{amsmath,amssymb, amsthm}
\newtheorem{theoremA}{Theorem}

\usepackage{iftex}
\ifPDFTeX
  \usepackage[T1]{fontenc}
  \usepackage{lmodern}
\else
  \usepackage[no-math]{fontspec}
\fi
\usepackage[hmargin=28mm,vmargin=26mm]{geometry}
\usepackage{xcolor}
\definecolor{linkblue}{HTML}{13495C}
\usepackage[unicode,colorlinks,allcolors=linkblue]{hyperref}
\hypersetup{
  pdftitle={Affine rescaling and Gross's periodicity problem},
  pdfsubject={Affine rescaling and rigidity of periodic entire functions},
  pdfkeywords={entire functions, iteration, periodicity, Wiman-Valiron theory}
}

\providecommand{\RevisionMode}{1}

\newif\ifRevised
\ifnum\RevisionMode=0\relax
  \Revisedfalse

\else
  \Revisedtrue
  \ifnum\RevisionMode=1\relax
    \hypersetup{hidelinks}

  \else

  \fi
\fi

\newtheorem{theorem}{Theorem}[section]
\newtheorem{lemma}[theorem]{Lemma}
\newtheorem{corollary}[theorem]{Corollary}
\newtheorem{remark}[theorem]{Remark}
\numberwithin{equation}{section}
\DeclareMathOperator{\Per}{Per}
\DeclareMathOperator{\id}{id}
\newcommand{\C}{\mathbb C}
\newcommand{\Z}{\mathbb Z}

\title{Wiman--Valiron rescaling in Gross's periodicity problem}
\author{Zimeng Ma}
\address{School of Mathematical Sciences and LPMC,Nankai University,
Tianjin 300071, P.R. China}
\email{1120260035@mail.nankai.edu.cn}
\author{Chengcheng Wang}
\address{Chern Institute of Mathematics and LPMC,
Nankai University,
Tianjin 300071, P.R. China}
\email{1120240012@mail.nankai.edu.cn}
\author{Xiao Yao}
\address{School of Mathematical Sciences and LPMC,Nankai University,
Tianjin 300071, P.R. China}
\email{yaoxiao@nankai.edu.cn}


\begin{document}

\begin{abstract}
Let \(f\) be a nonconstant entire function. We prove that if the
\(n\)th iterate \(f^n\) is periodic for some \(n\geq 2\), then \(f\)
is periodic, answering a question of Gross. 

We deduce this result from our rigidity theorem which may be of
independent interest. More precisely, if \(h,\varphi,\psi\) are nonconstant entire
functions and \(h\) is periodic, then \(h\circ\varphi=h\circ\psi\)
implies \(\psi=\pm\varphi+d\) for some constant \(d\).
The key ingredient of its proof is Bergweiler's rescaling formulation of the Wiman--Valiron theorem.
\end{abstract}

\maketitle

\section{Introduction}\label{sec:intro}

In 1966, Gross asked whether an entire function can be nonperiodic while its
second iterate is periodic~\cite{gross1966}. In 1968, he ruled out this
possibility for entire functions whose derivatives have no
zeros~\cite{gross1968}. The question
concerns the function as well as its possible periods.  We shall see that
the example \(f(z)=\cos(\pi z)\) below realizes the largest possible change in the period group.

In 2019, Li and Qiao gave the following partial answer
to Gross's question.

\begin{theoremA}[Li and Qiao {\cite{li-qiao}}]
\label{thm:LiQiao}
Let $f$ be a nonconstant entire function such that its
second iterate $f^2=f\circ f$ is periodic with
period $T\ne 0$.
If the sequence
\[
    \{f'(z+nT)\}_{n=1}^{\infty}
\]
does not converge locally uniformly to zero in $\mathbb{C}$,
then $f$ is periodic.
\end{theoremA}
For an entire function \(h\), we define the period group of $h$ by 
\[
  \Per(h)=\{T\in\C:h(z+T)=h(z)\text{ for every }z\in\C\}.
\]
We call \(h\) periodic if \(\Per(h)\ne\{0\}\). Put
\(f^0=\id\), \(f^{n+1}=f\circ f^{n}\) and
\(\Lambda_n=\Per(f^{ n})\) for \(n\ge 1\).

Our next result answers Gross's question in the negative and
shows that the period group can change only at the second iterate,
and then by at most a factor of two.
\begin{theorem}\label{thm:periods}
For every nonconstant entire function \(f\) and every \(n\ge 2\),
\begin{equation}\label{eq:period-groups}
  \Lambda_1\subseteq\Lambda_2=\Lambda_n\subseteq\tfrac12\Lambda_1,
  \qquad
  \tfrac12\Lambda_1=\{T\in\C:2T\in\Lambda_1\}.
\end{equation}
\end{theorem}
Here, the factor $2$ is  indeed sharp. For example,
\(f(z)=\cos(\pi z)\) has period \(2\) and satisfies \(f(z+1)=-f(z)\).
Since \(f\) is even, \(1\) is a period of \(f\circ f\).  

Let $f$ be a transcendental entire function. Suppose \(T\ne 0\) belongs to
\(\Lambda_n\) and set \(h=f^{n}\). We have
\begin{equation}\label{eq:commutation}
  h(f(z+T))=f(h(z+T))=f(h(z))=h(f(z)).
\end{equation}
This identity motivates the following rigidity theorem, which yields Theorem \ref{thm:periods}.

\begin{theorem}\label{thm:rigidity}
Let \(h\) be a nonconstant periodic entire function and let \(\varphi,\psi\)
be nonconstant entire functions. If \(h\circ \varphi=h\circ \psi\),  then there is a
unique pair \((\varepsilon,d)\in\{1,-1\}\times\C\) such that
\begin{equation}\label{eq:rigidity}
  \psi=\varepsilon \varphi+d,\qquad
  h(\varepsilon w+d)=h(w)\quad(w\in\C).
\end{equation}
\end{theorem}

The rigidity theorem also bears on the special case of the composition problem of
A. R\'enyi ~and C.~R\'enyi discussed by Eremenko~\cite{eremenko}.

\begin{corollary}
Let $f$ and $g$ be commuting nonconstant entire functions.
If $f\circ g$ is periodic, then 
at least one of $f$ and $g$ is periodic.
\end{corollary}

\begin{proof}
    Suppose that $f\circ g=g\circ f$ 
	with a nonzero period $T$. Since $g\circ f$ has period $T$, we have
	\[
	(f \circ g) (f(z+{T}))=(f \circ g) (f(z)).
	\]
	By Theorem~\ref{thm:rigidity},
	we have
	\[
	f(z+{T})=\varepsilon f(z)+c,
	\]
	where $\varepsilon\in\{1,-1\}$ and $c\in\mathbb{C}$.
	
	If $\varepsilon=-1$, then
	\[
	f(z+2T)=-f(z+T)+c=f(z).
	\]
	Thus $f$ is periodic.
	
	If $\varepsilon=1$, then $f(z+{T})=f(z)+c$.
	When $c=0$, $f$ is clearly periodic, and the conclusion follows.
	When $c\ne0$, we have
	\[
	g(f(z)+c)=g(f(z+T))=g(f(z)).
	\]
	It follows  that
	\[
	g(w+c)=g(w),\qquad w\in\mathbb{C}
	\]
    by the identity theorem, since \(f(\C)\) is open.  Hence $g$ is periodic.
\end{proof}

\begin{remark}\label{rk:outline}
We outline the proof of Theorem~\ref{thm:rigidity}. Without loss of generality, we can normalize
the period group of \(h\) to be \(\Z\).  After precomposing both
functions with \(\exp\) if necessary, we may also assume that
\(\varphi\) and \(\psi\) are transcendental. After possibly interchanging $\varphi$ and $\psi$, the maximum modulus function $M(r, \varphi)$ grows faster than $ M(r, \psi)$ along a sequence $(r_n)$ tending to infinity.  Then we can use a rescaling of Wiman--Valiron type which is already formulated by Bergweiler \cite{bergweiler}  to obtain
\(\varphi_j(u)\to e^u\) . Moreover, we show that under the same rescaling, a subsequence
of \((\psi_j)\) converges to a nonconstant entire function
\(\psi_\infty\). Both limits are locally uniform on \(\C\).

The main difficulty  here is that the values of \(\varphi\) at the centers
of the first rescaling need not be periods of \(h\). To overcome this difficulty, we use the exponential limit to get the modified centers \(w_j\)  such that \(\varphi(w_j)\in\Z\). Now, we can introduce a second rescaling about these points to get 
\(X_j(z)\to z\) and \(Y_j(z)\to qz\) locally uniformly on \(\C\),
where \(q\ne0\). By Lemma~\ref{lem:linear}, 
the exact identity \(Y_j=qX_j\) does already hold for all sufficiently large \(j\),
with \(q=\pm1\). This implies the
affine relation between \(\varphi\) and \(\psi\).

\end{remark}

The rest of the paper is organized as follows.
Section~\ref{sec:finiteness} explains how the finiteness of a family of holomorphic
germs turns a linear limit into an identity in Lemma~\ref{lem:linear}.
Section~\ref{sec:rescalings} constructs the two affine
rescalings, proves the rigidity theorem (Theorem~\ref{thm:rigidity}),
and applies it to periodic compositions. Finally, in
Section~\ref{sec:periods} we prove Theorem~\ref{thm:periods} and
characterize the new periods that can arise at the second iterate
(Corollary~\ref{cor:newperiods}).

\section{Finiteness of a family of holomorphic germs}\label{sec:finiteness}
In this section, we establish a local rigidity argument for germs using the periodicity of \(h\).  Write
\(D_R=\{z\in\C:|z|<R\}\) and \(M(r,h)=\max\limits_{|z|=r}|h(z)|\).
Suppose \(h\) has period \(1\). If two holomorphic functions \(X,Y\) vanish at
the origin, with \(Y'(0)\ne0\), and satisfy \(h(X)=h(c+Y)\), a local inverse of \(Y\) gives
\[
  h(\gamma(w))=h(c+w),\qquad \gamma=X\circ Y^{-1}.
\]

\ifnum\RevisionMode=2\relax\pagebreak[3]\fi
\begin{lemma}\label{lem:finiteness}
Let $h$ be a nonconstant entire function with period $1$ and let $K>0$. Only finitely many distinct holomorphic germs
$\gamma$ at $0$ satisfy the following conditions.
\begin{enumerate}
    \item[(1)] {$\gamma(0)=0$}, and there exists
    $c\in\mathbb{C}$ such that
    \[
        h({\gamma}(w))=h({c}+w)
    \]
    as germs at $0$.

    \item[(2)] The germ $\gamma$ can extend  holomorphically to some neighborhood of $[0,1]$,  and satisfies
    \[
       \sup_{0\leq t\leq 1} |{\gamma}(t)|\leq K.
    \]
\end{enumerate}

\end{lemma}

\begin{proof}
Suppose, to the contrary, that there exist infinitely many distinct germs $\gamma_j$ with corresponding constants $c_j$ satisfying  conditions (1) and (2). Moreover, noting that $h$ is periodic with the period  $1$, we can assume that  $0\leq \Re c_j<1$. And it is also known that there exists an analytic function $H$ on the punctured plane $\mathbb{C}^{*}=\mathbb{C}\backslash\{0\}$ such that $h(z)=H(e^{2\pi iz})$. 

By conditions (1), (2) and the identity theorem, we have
$h(c_j)=h(0)$ and
\[
    |h(c_j+t)|=|h(\gamma_j(t))|\leq M(K,h),
    \qquad 0\leq t\leq 1.
\]
Since $h$ is an entire function of period $1$,  we know that 
\begin{equation}\label{eq-line-growth}
\sup_{t\in\mathbb{R}}|h(c_j+t)|=\sup_{0\leq t\leq 1}|h(c_j+t)|=\sup_{0\leq t\leq 1}|h(\gamma_j(t))|\leq M(K, h).
\end{equation}
It follows that $h$ is uniformly bounded on $\{z: \Im z=\Im c_j\}$.   We claim  that $(\Im c_j)$ is bounded.  Otherwise, there exists a subsequence 
$(\Im c_{j_k})$ that converges  to either $+\infty $ or $ -\infty$.

{\noindent \bf Case 1: }  We first assume that 
$\lim\limits_{k\rightarrow\infty}\Im c_{j_k}=+\infty$. 
By \eqref{eq-line-growth}, $H$ is uniformly bounded on the circles
$|z|=e^{-2\pi \Im c_{j_k}}$. Applying the maximum principle on the
annuli between a fixed such circle and the smaller ones, we see
that $H$ is bounded in a punctured neighborhood of zero.  By Riemann's removable singularity theorem, we know that $z=0$ is removable for $H$, which implies that $H$ can be analytically extended to the whole complex plane. We continue to denote this extension by $H$.
  On the other hand, noting that $e^{2\pi i c_{j_k}}$ tends to zero as $k$ goes to infinity, we have 
$
H(e^{2\pi i c_{j_k}})=H(1)=H(0).
$
This contradicts the fact that $H^{-1}(H(0))$ is discrete in a neighborhood of zero. 

{\noindent \bf Case 2:} 
Now, if $\lim\limits_{k\rightarrow\infty}\Im c_{j_k}=-\infty$, the same argument applied to $H(1/z)$ shows that $\infty$ is a removable singularity of $H$. This implies that $H$ can be extended to $z=\infty$ analytically.  The discreteness of the level set at $\infty$ again gives a contradiction.

Since \(0\le\Re c_j<1\) and the imaginary parts are bounded,
the points \(c_j\) lie in a compact rectangle. As \(h\) is nonconstant
and \(h(c_j)=h(0)\), only finitely many distinct values of \(c_j\)
are possible. One can use the local form of $h$ \cite[p.~131]{Ahlfors} to see that  
for each $c\in \mathbb{C}$,
there exist at most finitely many germs $\gamma$ at $0$ with $\gamma(0)=0$ such that
$$
h(\gamma(w))=h(c+w). 
$$
Combining these facts, we deduce that only finitely many germs $\gamma_j$ are possible.
\end{proof}

\begin{lemma}\label{lem:linear}
Let \(h\) be a nonconstant entire function with period $1$  and suppose \(X_j,Y_j\) are
entire functions vanishing at  \(z=0\).  Assume that for each $j$, \(h(X_j)=h(c_j+Y_j)\)
for some \(c_j\in\C\) and that, locally uniformly on \(\C\),
\begin{equation}\label{eq:linear-limits}
  X_j(z)\longrightarrow z,\qquad
  Y_j(z)\longrightarrow qz,\qquad q\ne0.
\end{equation}
Then \(q=\pm1\) and \(Y_j=qX_j\) for sufficiently large \(j\).
\end{lemma}

\begin{proof}
Choose \(R\) with \(|q|R>3\). For sufficiently large  \(j\), by Rouch\'e's theorem, there exists  exactly one simple solution 
of 
$$Y_j(z)=w$$
in \(D_R\) for each $w \in  D_2$  and we denote it by \(z=\rho_j(w)\).  It is easy to see that $\rho_j(0)=0$  and $\rho_j(w)$ converges to $\frac{w}{q}$ on $D_2$  locally uniformly. We write $\gamma_j=X_j\circ \rho_j$. 
Since \(\rho_j(0)=0\), we have \(\gamma_j(0)=0\) and
\begin{equation}\label{eq-inverse-limits}
  \gamma_j(w)\longrightarrow \frac{w}{q},\qquad
h(\gamma_j(w))=h(c_j+w)\qquad(w\in D_2).
\end{equation}
In particular, the \(\gamma_j\) are uniformly bounded on \([0,1]\). By
Lemma~\ref{lem:finiteness} and \eqref{eq-inverse-limits}, we have $$
\gamma_j(w)=\frac{w}{q}
$$
for $j$ sufficiently large.  Consequently \(Y_j=qX_j\) locally, hence on \(\C\) by the identity
	theorem. It follows that
	\[
	h\left(\frac{w}{q}\right)=h(c_j+w)\qquad (w\in\C).
	\]
	Comparing the period groups of the two sides yields
	$q\Per(h)=\Per(h)$. Since $\Per(h)=\omega\Z$ for some
$\omega\ne0$, we obtain 
	$q\Z=\Z$, and so $q=\pm1$.
\end{proof}

\section{Two affine rescalings in Gross's periodicity problem}\label{sec:rescalings}
\subsection{The first rescaling of Wiman-Valiron type}

We use the following result of Bergweiler \cite{bergweiler}.
\begin{lemma}\label{lem:bergweiler}
Let \(f\) be a transcendental entire function. There exists an exceptional
set \(F\subset[1,\infty)\) of finite logarithmic measure,
\[
  \int_F\frac{dt}{t}<\infty,
\]
such that, for every sequence \((z_k)\) satisfying
\[
  |f(z_k)|=M(|z_k|,f),\qquad |z_k|\notin F,\qquad z_k\to\infty,
\]
we have \(f'(z_k)\ne0\) for all sufficiently large \(k\).
Put \(\nu_k=\nu(|z_k|,f)\), \(s_k=f(z_k)\), where \(\nu(r,f)\)
is the central index. Then
\begin{equation}\label{eq:wiman-valiron}
  \frac{f\left(z_k+\dfrac{z_k}{\nu_k}z\right)}{s_k}
  \longrightarrow e^z,\qquad
  \frac{f\left(z_k+\dfrac{f(z_k)}{f'(z_k)}z\right)}{s_k}
  \longrightarrow e^z
\end{equation}
locally uniformly on \(\C\) as \(k\to\infty\).
\end{lemma}

\begin{remark}
The second renormalization included  in \eqref{eq:wiman-valiron} is not explicitly presented in \cite{bergweiler}, but it follows from the first limit. Differentiation at zero gives
$z_k f'(z_k)/(\nu_k s_k)\to 1$, so the two rescaling factors are
asymptotically equivalent.
\end{remark}

\begin{lemma}\label{lem:maximum}
Let \(h,\varphi,\psi\) be nonconstant entire functions such that
\begin{equation}\label{eq:h,pi,psi}
 h\circ\varphi=h\circ\psi.    
\end{equation}
 Suppose that at least one of \(\varphi,\psi\) is a transcendental entire function.
After interchanging \(\varphi,\psi\) if necessary, there exists a sequence
\((z_j)\) with \(r_j=|z_j|\to\infty\) such that
\[
  |\varphi(z_j)|=M(r_j,\varphi)\ge M(r_j,\psi),\qquad \varphi(z_j)\varphi'(z_j)\ne0.
\]
Setting
\begin{equation}\label{eq:first-affine}
  s_j=\varphi(z_j),\qquad
  L_j(u)=z_j+\frac{s_j}{\varphi'(z_j)}u,\qquad S_j(w)=\frac{w}{s_j},
\end{equation}
we have \(|s_j|\to\infty\) and
\begin{equation}\label{eq:first-limits}
  \begin{aligned}
    \varphi_j(u)&=(S_j\circ \varphi\circ L_j)(u)\longrightarrow e^u,\\
    \psi_j(u)&=(S_j\circ \psi\circ L_j)(u)\longrightarrow \psi_\infty(u),
  \end{aligned}
\end{equation}
locally uniformly on \(\C\), where \(\psi_\infty\) is a nonconstant entire function. Moreover, we have
\begin{equation}\label{eq:normalizations}
  \varphi_j(0)=\varphi_j'(0)=1,\qquad |\psi_j(0)|\le1,\qquad h(s_j\varphi_j)=h(s_j\psi_j).
\end{equation}
\end{lemma}
\begin{proof}
After interchanging \(\varphi\) and \(\psi\) if necessary, we 
assume 
\[
  E=\{r\ge1:M(r,\varphi)\ge M(r,\psi)\}
\]
has infinite logarithmic measure.
Thus this implies that \(\varphi\) must be  transcendental. Otherwise, both $\varphi$ and $\psi$ would be polynomials.

Applying Lemma~\ref{lem:bergweiler} to \(\varphi\),  we can choose a sequence of 
maximum-modulus points \(z_j\) of \(\varphi\) with \(r_j=|z_j|\in E\setminus F\)
and \(r_j\to\infty\). Then \(|s_j|=M(r_j,\varphi)\to\infty\) and \(s_j\varphi'(z_j)\ne0\) for $j$ sufficiently large.
With \(L_j,S_j\) as in \eqref{eq:first-affine}, the second limit in
\eqref{eq:wiman-valiron} gives \(\varphi_j(u)\to e^u\) locally
uniformly on \(\C\). Since \(r_j\in E\),
\[
  |\psi_j(0)|=\frac{|\psi(z_j)|}{|s_j|}
  \le\frac{M(r_j,\psi)}{M(r_j,\varphi)}\le1.
\]
The remaining identities in \eqref{eq:normalizations} follow from
\eqref{eq:h,pi,psi} and \eqref{eq:first-affine}.

Now, we claim that $\{\psi_j\}$ is a normal family. 
Fix \(R>0\) and choose \(C>1\) with \(|\varphi_j|\le C\) on \(D_R\) for sufficiently
large \(j\). Choose points \(p_j,q_j\) of moduli \(2C,3C\), respectively, such that
$$
|h(s_jp_j)|=\max_{|z|=2C}|h(s_jz)|, \quad |h(s_jq_j)|=\max_{|z|=3C}|h(s_jz)|. 
$$ By \eqref{eq:normalizations}, for any $u\in D_R$, 
\[
  |h(s_j\psi_j(u))|\le M(C|s_j|,h)<\min\{|h(s_jp_j)|,|h(s_jq_j)|\}.
\]
Thus $\psi_j$ omits $p_j$ and $q_j$ on $D_R$ for all sufficiently large $j$. Since
$$\max\{|p_j|, |q_j|\}\leq 3C, \quad |p_j-q_j|\geq C\geq 1,$$ by generalized Montel's theorem,
$\{\psi_j\}$ is normal on $D_{R}$. 
Since $R$ is arbitrary and $|\psi_j(0)|\le1$, a diagonal argument gives
a subsequence converging locally uniformly on $\mathbb{C}$ to an
entire function \(\psi_\infty\).

\ifnum\RevisionMode=2\relax\enlargethispage{.85\baselineskip}\fi
It remains to show that \(\psi_\infty\) is nonconstant. For each \(j\), choose \(v_j\) with \(|v_j|=2\) such that
\[
|h(s_jv_j)|=M(2|s_j|,h).
\]
Again, we can pass to a subsequence to assume that \(v_j\to v\), where \(|v|=2\). Since \(v\ne0\), the function \(e^u-v\) has a simple zero \(t\). As
\[
\varphi_j(u)-v_j\longrightarrow e^u-v
\]
locally uniformly on \(\mathbb C\), by Hurwitz's theorem, there exist points \(t_j\to t\) such that
\[
\varphi_j(t_j)=v_j.
\]
Since
\[
\begin{aligned}
M(2|s_j|,h)
&=|h(s_jv_j)|=|h(s_j\varphi_j(t_j))|\\
&=|h(s_j\psi_j(t_j))|\le M\bigl(|s_j|\,|\psi_j(t_j)|,h\bigr),
\end{aligned}
\]
 it follows that
\[
|\psi_j(t_j)|\ge 2
\]
by the maximum modulus principle. By the locally uniform convergence of $\psi_j$, we have
\[
|\psi_\infty(t)|
=\lim_{j\to\infty}|\psi_j(t_j)|
\ge 2>1\ge|\psi_\infty(0)|.
\]
Thus \(\psi_\infty\) is nonconstant.
\end{proof}

\subsection{The second rescaling and the proof of rigidity}
The center of \(L_j\) in \eqref{eq:first-affine} is a maximum-modulus
point of \(\varphi\). Its value \(s_j\) need not lie on a period line.
The exponential limit allows us to move the center to an exact period
while retaining a nonzero derivative in the second coordinate.

\begin{proof}[Proof of Theorem~\ref{thm:rigidity}]
Without loss of generality, 
we assume \(\Per(h)=\Z\). Moreover, we can further assume that \(\varphi,\psi\) are transcendental entire functions. Otherwise, we can precompose them with \(\exp\). The resulting affine relation holds on
\(\exp(\C)=\C\setminus\{0\}\) and hence on \(\C\) by continuity.

By
Lemma~\ref{lem:maximum}, after interchanging \(\varphi\) and \(\psi\) if necessary, there are two sequences of 
rescaled functions \(\varphi_j\) and \(\psi_j\), where
\[
\begin{aligned}
\varphi_j(u)
&=(S_j\circ\varphi\circ L_j)(u)
=\frac{\varphi(L_j(u))}{s_j},\\
\psi_j(u)
&=(S_j\circ\psi\circ L_j)(u)
=\frac{\psi(L_j(u))}{s_j}
\end{aligned}
\]
and \[
s_j=\varphi(z_j),\qquad
|s_j|=M(r_j,\varphi)\longrightarrow\infty.
\]
Moreover,
\[
\varphi_j(u)\longrightarrow e^u,\qquad
\psi_j(u)\longrightarrow\psi_\infty(u)
\]
locally uniformly on \(\mathbb C\).  Here $\psi_\infty$ is a nonconstant entire function.  After passing to a subsequence, we can assume that $$\lim_{j\rightarrow\infty}\frac{s_j}{|s_j|}=e^{i\theta}$$ for some $\theta$.  Since \(\psi_\infty\) is nonconstant, there exists \(x\in(-1,1)\) such that
\(\psi_\infty'(x-i\theta)\ne0\). Set
\begin{equation}\label{eq:integer-center}
  u_0=x-i\theta,\quad m_j=[ |s_j|e^x],\qquad
  \lim_{j\rightarrow\infty}\frac{m_j}{s_j}=e^{u_0},\qquad
  q=\frac{\psi_\infty'(u_0)}{e^{u_0}}\ne0,
\end{equation}
where $m_j$ is the integer part of $|s_j|e^x$.  
By \eqref{eq:first-limits}, \(\varphi_j(u)-m_j/s_j\) converges
locally uniformly to \(e^u-e^{u_0}\), which has a simple zero at
\(u_0\). Thus, by Hurwitz's theorem, there exists a sequence $(u_j)$
such that $\varphi_j(u_j)=\frac{m_j}{s_j}$ and $\lim_{j\rightarrow\infty}u_j=u_0$.%

Write \(w_j=L_j(u_j)\) and \(c_j=\psi(w_j)\).
Then 
$$\varphi(w_j)=\varphi(L_j(u_j))=s_j\varphi_j(u_j)=m_j$$
 and by the chain rule,
 $$
\varphi'(w_j)=\varphi'(L_j(u_j))=\varphi_{j}'(u_j)\varphi'(z_j)\neq 0
 $$
 for sufficiently large \(j\), since \(\varphi_j'(u_j)\to e^{u_0}\). 
 Define
\begin{equation}\label{eq:second-affine}
  R_j(z)=w_j+\frac{z}{\varphi'(w_j)},\qquad
  X_j=\varphi\circ R_j-m_j,\qquad Y_j=\psi\circ R_j-c_j.
\end{equation}
Both functions vanish at the origin. Since \(m_j\) is an integer, we have
\begin{equation}\label{eq:second-identity}
  h(X_j)=h(\varphi\circ R_j)=h(\psi\circ R_j)=h(c_j+Y_j).
\end{equation}

In order to apply Lemma \ref{lem:linear}, we need to consider the asymptotic behavior of {the derivatives} of $X_j$ and $Y_j$. We introduce 
\(\delta_j=\frac{1}{s_j\varphi_j'(u_j)}\). By the chain rule, we have
\begin{align*}
R_j(z)=&w_j+\frac{z}{\varphi'(w_j)}=L_{j}(u_j)+\frac{z}{\varphi_{j}^{'}(u_j)\varphi'(z_j)}\\
=&L_{j}(u_j)+\delta_j\frac{s_j}{\varphi'(z_j)}z=L_{j}(u_j+\delta_j z). 
\end{align*}
It follows that
\[
  X_j(z)
  =\varphi(L_j(u_j+\delta_j z))-\varphi(L_j(u_j))=s_j\bigl(\varphi_j(u_j+\delta_j z)
    -\varphi_j(u_j)\bigr).
\]
Similarly,
\[
  Y_j(z)=s_j\bigl(\psi_j(u_j+\delta_j z)
  -\psi_j(u_j)\bigr).
\]
Differentiating with respect to $z$, we obtain
\[
\begin{aligned}
  X_j'(z)=s_j\delta_j
    \varphi_j'(u_j+\delta_j z),\ Y_j'(z)=s_j\delta_j
    \psi_j'(u_j+\delta_j z).
\end{aligned}
\]
Consequently,
\[
  X_j'(z)=\frac{\varphi_j'(u_j+\delta_jz)}{\varphi_j'(u_j)}\longrightarrow1,\qquad
  Y_j'(z)=\frac{\psi_j'(u_j+\delta_jz)}{\varphi_j'(u_j)}\longrightarrow q
\]
locally uniformly. Integration from zero gives \eqref{eq:linear-limits}.

Thus, Lemma~\ref{lem:linear} yields \(q=\pm1\) and \(Y_j=qX_j\) for large \(j\).
Fix one such \(j\). Since \(R_j\) is onto, \(\psi=q\varphi+d\), with
\(d=c_j-qm_j\). The identity 
$$h(qw+d)=h(w)$$ holds on the open set
\(\varphi(\C)\), and hence on \(\C\).  
\end{proof}

This settles the case of a periodic outer function in the composition
question discussed by Eremenko~\cite{eremenko}. Indeed, if \(h\) and \(g\) are nonconstant entire functions,
\(h\) is periodic, and \(T\ne0\) is a period of \(h\circ g\), then
Theorem~\ref{thm:rigidity} applied to \(h(g(z+T))=h(g(z))\) gives
either \(g(z+T)=g(z)+d\) or \(g(z+T)=d-g(z)\) for some \(d\in\C\).
In the second case,
\(2T\) is a period of \(g\). In the first case \(g\) need not have a
period. For example, \(h(w)=e^w\) and \(g(z)=z+e^z\) give \(T=d=2\pi i\).
Any period of \(g\) would be a period of \(g'\), hence an integer
multiple of \(2\pi i\), and only the zero multiple fixes \(g\).

\section{Period groups of the iterates}\label{sec:periods}

\begin{proof}[Proof of Theorem \ref{thm:periods}]
For every fixed $n\geq 2$, we have
	\[
	\Lambda_1\subseteq\Lambda_2\subseteq\Lambda_n.
	\]
	If $\Lambda_n=\{0\}$, there is nothing to prove. Next, we assume that
	$\Lambda_n=\mathbb{Z}$ without loss of generality. 
Thus, we only need to show that 
	$1\in\Lambda_2$ and $2\in\Lambda_1$.
	We have
	\[
	f^{n}(f(z+1))=f(f^{n}(z+1))
	=f(f^{n}(z))=f^{n}(f(z)).
	\]
	Applying Theorem \ref{thm:rigidity} with $h=f^n$, $\varphi(z)=f(z)$, and $\psi(z)=f(z+1)$,
	we obtain
	\[
	f(z+1)=\varepsilon f(z)+d,\qquad f^{n}(\varepsilon z+d)=f^{n}(z),
	\]
	where $\varepsilon\in\{1,-1\}$ and $d\in\mathbb{C}$.
	
	\medskip
	\noindent
	\textbf{Case 1.} $\varepsilon=1$.
	The second identity gives \(d\in\Lambda_n=\Z\). 
	Since $f(z+1)=f(z)+{d}$, we obtain
	\[
	f(z+m)=f(z)+md,\qquad m\in\mathbb{Z}.
	\]
	It follows by induction that
	\[
	f^{j}(z+1)=f^{j}(z)+d^j,
	\qquad j\geq 1.
	\]
	Taking $j=n$, we obtain
	\[
	\begin{aligned}
		f^{n}(z+1)
		=f^{n}(z)+d^{n}.
	\end{aligned}
	\]
	 Thus  $d=0$, and hence
	$1\in\Lambda_1$. 
	
\ifnum\RevisionMode=1\relax\pagebreak[3]\fi
	\medskip
	\noindent
	\textbf{Case 2.} $\varepsilon=-1$.
	 Then
	\[
	f(z+1)=d-f(z),\qquad  
	f^{n}(d-z)=f^{n}(z).
	\]
	We have
	\[
	\begin{aligned}
		f(z+2)
		=d-f(z+1)
		=d-\bigl(d-f(z)\bigr)
		=f(z),
	\end{aligned}
	\]
	and thus $2\in\Lambda_1$.
	It remains to show that $1\in\Lambda_2$.
	 Observe that
	\[
	f^2(z+1)=f\bigl(d-f(z)\bigr).
	\]
	Thus, we only need to prove that $f(d-z)=f(z)$.
	We have
	\[
	\begin{aligned}
		f^{n}\bigl(f(d-z)\bigr)
		=f\bigl(f^{n}(d-z)\bigr)
		=f\bigl(f^{n}(z)\bigr)
		=f^{n}\bigl(f(z)\bigr).
	\end{aligned}
	\]
By Theorem \ref{thm:rigidity}, there exists a constant $a\in\mathbb{C}$
such that either $f(d-z)=f(z)+a$ or $f(d-z)=a-f(z)$.

If \(f(d-z)=f(z)+a\), replacing \(z\) by \(d-z\) gives
	\[
	f(z)=f(d-z)+a=f(z)+2a,
	\]
	and thus $a=0$.
If \(f(d-z)=a-f(z)\), let $z_0=(d-1)/2$. 
	 Then
	\[
	\begin{aligned}
		a-f(z_0) =f(d-z_0)=f(z_0+1)
		=d-f(z_0).
	\end{aligned}
	\]
Thus \(a=d\), and therefore
	$ f(d-z)=d-f(z).$

By induction, we have
	\[
	f^{n}(d-z)=d-f^{n}(z).
	\]
	Since $f^{n}(d-z)=f^{n}(z)$, we obtain
	\[
	f^{n}(z)=d-f^{n}(z).
	\]
	Therefore,
	\[
	f^{n}(z)\equiv \frac{d}{2},
	\]
	a contradiction.
    Hence, we must have
	\[
	f(d-z)=f(z).
	\]
	Consequently,
	\[
	\begin{aligned}
		f^2(z+1)
		=f\bigl(f(z+1)\bigr)
		=f\bigl(d-f(z)\bigr)
		=f\bigl(f(z)\bigr)
		=f^2(z).
	\end{aligned}
	\]
	Hence \(1\in\Lambda_2\).
    
    Combining these inclusions with
	$\Lambda_1\subseteq\Lambda_2\subseteq\Lambda_n$, we obtain
	\[
	\Lambda_1\subseteq\Lambda_2=\Lambda_n
	\subseteq\frac12\Lambda_1.\ifRevised\qedhere\fi
	\]
\end{proof}

\begin{corollary}\label{cor:newperiods}
Let \(f\) be a nonconstant entire function and let \(T\ne0\).
Then
\[
  T\in\Per(f^2)\setminus\Per(f)
\] if and only if there is
an \(a\in\C\) such that \(F(z)=f(z+a)-a\) satisfies
\[
  F(-z)=F(z),\qquad F(z+T)=-F(z)
  \quad (z\in\C).
\]
\end{corollary}

\begin{proof}
Suppose that \(T\in\Per(f^2)\setminus\Per(f)\).
By Theorem~\ref{thm:periods}, \(2T\) is a period of \(f\).
Applying Theorem~\ref{thm:rigidity} to \(f(f(z+T))=f(f(z))\)
gives
\[
  f(z+T)=\varepsilon f(z)+d,\qquad
  f(\varepsilon z+d)=f(z),
\]
where \(\varepsilon=\pm1\). If \(\varepsilon=1\), then
\(f(z)=f(z+2T)=f(z)+2d\), so \(d=0\), contrary to
\(T\notin\Per(f)\). Thus \(\varepsilon=-1\), and taking
\(a=d/2\) gives both identities for \(F\).

Conversely, these identities imply
\[
  F^2(z+T)=F(-F(z))=F^2(z).
\]
Since \(F\) is nonconstant, \(T\) is not a period of \(F\).
The conclusion follows from \(F^j(z)=f^j(z+a)-a\) for \(j=1,2\).
\end{proof}

\section*{Acknowledgements}
Xiao Yao would like to thank Professor Yuhua Li for suggesting Gross's
periodicity problem  in 2017 and for the many fruitful
discussions  with him about  the application of the Zalcman--Pang rescaling technique since then, and also to Professor Liangwen Liao for drawing his attention of the Wiman--Valiron rescaling result formulated by Walter Bergweiler, which plays an important role in our paper. 

We also thank Dr.~Xingyu Li for recent discussions
on Wiman--Valiron theory. These discussions led us to realize that
we could simplify the proof and dispense with Ahlfors' three islands
theorem by making direct use of the limiting function \(e^z\) in
Bergweiler's rescaling theorem~\cite{bergweiler}.

\section*{Funding}
This work was supported by the National Natural Science
Foundation of China (grant number 12371074)
and the Fundamental Research Funds for the Central Universities
(grant number 63263084).
\section*{Data availability}
No data was used for the research described in the article.

\section*{AI disclosure}
We would like to explain how ChatGPT (OpenAI) contributed to
our work on Gross's periodicity problem. We initiated and guided
a series of discussions with ChatGPT~6.2, which initially suggested
several possible approaches to the problem. None of these involved
Wiman--Valiron rescaling. Inspired by these suggestions, we had
the idea of combining Wiman--Valiron rescaling with Ahlfors'
three islands theorem. We explored this approach further with
ChatGPT~6.3. In the course of these discussions, we recognized that
the argument can be greatly simplified by  a more general rigidity principle, which
we subsequently formulated as the rigidity theorem for periodic
outer functions. This general principle had not previously been
suggested by ChatGPT~6.3.

We also used ChatGPT~6.3 to help revise the manuscript,
improve the English, and check the mathematical arguments.
We take full responsibility for the mathematical content, the
references, and the final presentation of the paper.

\end{document}